\documentclass[a4paper,11pt]{article}
\usepackage{latexsym}
\usepackage{amssymb}
\usepackage{enumerate}
\usepackage{amsfonts}
\usepackage{amsmath}
\usepackage{cases}
\usepackage[toc,page]{appendix} 
\usepackage{graphicx} 
\usepackage[paper=a4paper,left=30mm,right=20mm,top=25mm,bottom=30mm]{geometry}
    
\newcommand{\qed}{$\Box$}

\newenvironment{@abssec}[1]{%
    \if@twocolumn

      \section*{#1}%
    \else

      \vspace{.05in}\footnotesize
      \parindent .2in
 {\upshape\bfseries #1. }\ignorespaces
    \fi}

    {\if@twocolumn\else\par\vspace{.1in}\fi}

\newenvironment{keywords}{\begin{@abssec}{\keywordsname}}{\end{@abssec}}

\newenvironment{AMS}{\begin{@abssec}{\AMSname}}{\end{@abssec}}

\newcommand\keywordsname{Key words}
\newcommand\AMSname{AMS subject classifications}
\newcommand\AMname{AMS subject classification}
\newtheorem{theorem}{Theorem}

 \newtheorem{proposition}[theorem]{Proposition}

\def\qed{\vbox{\hrule height0.6pt\hbox{%
  \vrule height1.3ex width0.6pt\hskip0.8ex
  \vrule width0.6pt}\hrule height0.6pt
 }}

\newcommand\smallO{
  \mathchoice
    {{\scriptstyle\mathcal{O}}}
    {{\scriptstyle\mathcal{O}}}
    {{\scriptscriptstyle\mathcal{O}}}
    {\scalebox{.7}{$\scriptscriptstyle\mathcal{O}$}}
  }

\title{The principal eigenfunction of the Dirichlet Laplacian with
prescribed numbers of critical points on surfaces of revolution}

 \author{
Putri Zahra Kamalia$^{\dagger,1,*}$ \quad \quad Shigeru Sakaguchi $^{2,**}$
}

\date{}
\begin{document}
\setcounter{equation}{0}
\setcounter{theorem}{0}
\maketitle

\begingroup
\renewcommand{\thefootnote}{}
\footnotetext{\textsuperscript{$\dagger$} Corresponding author. 

\textsuperscript{1} Department of Mathematics, Faculty of Mathematics and Natural Sciences, Universitas Indonesia, Depok 16424, Indonesia (\texttt{putri.zahra@sci.ui.ac.id}).

\textsuperscript{*} PZK is funded by Indonesian Endowment Fund for Education (LPDP) on behalf of the Indonesian Ministry of Higher Education, Science and Technology and managed under the EQUITY Program (Contract No. 4302/B3/DT.03.08/2025 and 573/PKS/R/UI/2025).

\textsuperscript{2}Admissions Center, Tohoku University, Sendai, 980-8576, Japan (\texttt{sigersak@tohoku.ac.jp}) 

\textsuperscript{**} SS was partially supported by the Grant-in-Aid
for Scientific Research  (C) ($\sharp$ 26K06856)  of
Japan Society for the Promotion of Science.

}
\endgroup

\begin{abstract}
For a surface of revolution embedded in $\mathbb{R}^3$ which is symmetric with respect to a hyperplane $H$ perpendicular to the axis of rotation, we construct  a domain symmetric with respect to $H$ whose principal eigenfunction  for the Laplace-Beltrami operator under the Dirichlet boundary condition has exactly a prescribed even number of critical points. Moreover, the exact locations of all the critical points are specified.
 \end{abstract}

\


\pagestyle{plain}
\thispagestyle{plain}


\section{Introduction}
\label{introduction}

Let $M=(M,g)$ be a surface of revolution embedded in $\mathbb{R}^3$ with the induced metric $g$, and let  $H$ be a hyperplane perpendicular to the axis of rotation. Suppose that $M$ is symmetric with respect to $H$. To be precise, let $C$ be a regular plane curve parameterized by 
\begin{equation*}
\begin{cases}
x_1=\psi(r),\\
x_2=0,  \qquad \left( r \in \mathbb{R} \right) \\ 
x_3=\chi(r),
\end{cases}
\end{equation*}
where both functions $\psi $ and $\chi$ belong to $C^2(\mathbb{R})$ satisfying
\begin{align}
& \psi >0,\  \chi^\prime>0 \ \mbox{ and }\  (\psi^\prime)^2+(\chi^\prime)^2 =1& \mbox{ in } \mathbb{R},\label{conditions on M}
 \\
 &\psi(r)=\psi(-r)\  \mbox{ and } \ \chi(-r)=-\chi(r) & \mbox{ for every } r \in \mathbb R.\label{even an odd}
 \end{align}
 Then  the surface of revolution $M$ in $\mathbb{R}^3$ is obtained by a revolution around the $x_3$-axis of the curve $C$. The parameterization of $M$ is given by
\begin{equation}
\begin{cases}
x_1=\psi(r) \cos \theta, \\
x_2=\psi(r) \sin \theta,   \qquad \left( (r,\theta) \in \mathbb{R}\times [0,2\pi )\right)\\ 
x_3=\chi(r)
\end{cases}
\end{equation} 
with local coordinates $x^1=r, x^2=\theta$,  and the hyperplane $H$ is given by $\{x \in \mathbb R^3\, :\, x_3=0\}$. The Riemannian metric $g=(g_{ij})$ on $M$ is given by
\begin{equation*}
(g_{ij})_{i,j=1,2}=
\begin{pmatrix}
1 & 0 \\
0 & \psi^2(r)
\end{pmatrix},
\end{equation*}
the area element on $M$ is $dV_g=\sqrt{|g|} dr d\theta=\psi dr d\theta$, and
the Riemannian gradient $\nabla_g u$ of $u$ with respect to $g$ on $M$ is  given by
 \begin{equation*}
 \nabla_{g} u =
 \begin{pmatrix}
 \partial_r u \\[0.25cm]
 \dfrac{1}{\psi^2(r)} \partial_\theta u
 \end{pmatrix}.
 \end{equation*}
Hence, the Laplace-Beltrami operator $\Delta_g$ on $M$ is given by
\begin{equation}
    \Delta_g u=u_{rr}+\dfrac{\psi^\prime}{\psi}u_r+\dfrac{1}{\psi^2}u_{\theta\theta}. \label{LB1}
\end{equation} 

For a domain $D$ in $M$ which is also symmetric with respect to $H$ and includes the circle $M\cap H$, we consider the principal eigenvalue problem for $\Delta_g$ on $D$ under the Dirichlet boundary condition
\begin{equation}\label{LB}
\begin{cases} 
\Delta_g u+\lambda_1u=0\ \mbox{ in }D,\\[7pt]
u>0\ \mbox{ in }D, \quad u=0\ \mbox{ on }\partial D ,\\[7pt]
 \|u\|_{L^2(D)}=1,
\end{cases}
\end{equation}
where $\lambda_1$ is the principal eigenvalue of  $\Delta_g$ on $D$. 

The aim of this paper is to establish the existence of such a symmetric domain $D$ whose principal eigenfunction $u$ of \eqref{LB} has exactly a prescribed even number of critical points. Moreover, we aim to specify the exact locations of all the critical points of $u$. Because of the symmetry of $D$ and the uniqueness of the principal eigenfunction $u$ of \eqref{LB}, $u$ always has at least two critical points on $M\cap H$.

The relationship between surface geometry and the existence of a stable non-constant stationary solution, commonly known as a \textit{pattern},  to a reaction-diffusion equation on surfaces has been studied by many authors. See  \cite{bandle2012, punzo2013, sonego2018, ks2022ce, sonego2024} for studies particularly on surfaces of revolution.
The geometry of these surfaces plays an important role in determining the existence and properties of patterns.
For surfaces of revolution without boundary, Punzo \cite[Theorem 2.2, p.~96]{punzo2013} established the existence of a nonlinear reaction term for which the corresponding reaction-diffusion equation admits a pattern. The solution constructed in the proof has exactly two critical points located at the two poles of the surface. Related studies have also considered surfaces of revolution with boundary. In particular, S\^{o}nego \cite[Theorem 4.5, p.~1202]{sonego2018} investigated reaction-diffusion equations with variable diffusivity and Dirichlet boundary conditions, focusing on the existence and nonexistence of patterns whose radial derivative vanishes at an interior point.  More recently, S\^{o}nego \cite{sonego2024} studied the existence and nonexistence of patterns for more general reaction-diffusion equations on surfaces of revolution under Dirichlet boundary conditions, including applications to the Allen-Cahn and Fisher-KPP equations. In our previous work \cite[Theorem 1.1, p.~2384]{ks2022ce}, by employing the regular perturbations of the standard torus embedded in $\mathbb R^3$, we constructed topological tori together with patterns of reaction-diffusion equations with exactly $4n$ critical points for sufficiently large $n$.

There have been many studies on critical points of eigenfunctions for the Laplace-Beltrami operator on Riemannian manifolds. See \cite{jnt2001} for a survey on such studies, and see also \cite{magnanini2016} for a survey on the study of critical points of solutions of elliptic and parabolic equations. In  particular, Enciso and Peralta-Salas  \cite[Theorem 1.2, p.~198]{ep2015} showed that for any compact $d$-dimensional Riemannian manifolds with $d \ge 3$, one can find a metric in such a way that the first nontrivial eigenfunction can have as many non-degenerate critical points as one wants. 
In addition, in our previous work \cite[Theorem 1, p.2]{ks2022jmaa}, by employing the same regular perturbations of the standard torus as in \cite{ks2022ce}, we show that the principal eigenfunction under the Dirichlet boundary condition on the upper half of the perturbed torus  has exactly $2n$ critical points for sufficiently large $n$.

In this paper, we extend the analysis of the principal eigenvalue problem for the Laplace-Beltrami operator under the Dirichlet boundary condition beyond the upper halves of the perturbed tori to a broader class of symmetric domains  in symmetric surfaces of revolution. 
The main result of this paper is stated as follows.

\newpage
\begin{theorem}\label{main theorem}
For every $n\in \mathbb N$, symmetric domains $D$ are constructed in such a way that each of the principal eigenfunctions $u$ of \eqref{LB} has exactly $2n$ critical points. Moreover, all the critical points stem from the symmetry of $D$.
\end{theorem}

This paper is organized as follows. In Section 2, we introduce a class of symmetric domains $D_0$ in $M$ and consider the principal eigenvalue problem \eqref{LB} where $D$ is replaced by $D_0$. Then we show that the set of critical points of its principal eigenfunction exactly equals  the circle $M\cap H$. In Section 3, we introduce small perturbations of the boundary of $D_0$ in $M$ and establish the existence of the principal eigenfunction on the perturbed domain $D_\varepsilon$ by using the implicit function theorem as in \cite[Example 3.2, pp.~32--33]{henry2005}. In Section 4, we prove Theorem \ref{main theorem} by showing that all the critical points of  the principal eigenfunction stem from the symmetry of $D_\varepsilon$. The key is Proposition \ref{C1(0)}, whose proof is simpler than, and different from,  that of \cite[Proposition 4.1, p.~8]{ks2022jmaa}. This difference made the statement of Theorem \ref{main theorem} stronger than that of the previous \cite[Theorem 1, p.~2]{ks2022jmaa}. Finally, the Appendix provides illustrative examples of the results discussed in the paper.

\setcounter{equation}{0}
\setcounter{theorem}{0}

\section{Preliminary}
\label{sec: Preliminary}

 For given  $\rho>0$, let $D_0$ be the domain in $M$ defined by $D_0=\lbrace x\in M | -\rho<x_3<\rho\rbrace$.   Set $R=\chi^{-1}(\rho)>0$. Let $\Phi$ be the principal eigenfunction that corresponds to the principal eigenvalue $\lambda_1$ of \eqref{LB} where $D$ is replaced by $D_0$. By the rotational symmetry of $D_0$ about the $x_3-$axis and the rotational invariance of the Laplace-Beltrami operator $\Delta_g$, the principal eigenfunction $\Phi$  depends only on $r$ and satisfies
 \begin{equation}
 \label{principal eigenfunction}
 -\frac 1\psi(\psi \Phi^\prime)^\prime=\lambda_1 \Phi \ \mbox{ and }\ \Phi > 0\ \mbox{ in } (-R,R), \ \Phi(\pm R)=0,\ \int_{-R}^R\Phi^2\psi dr = \frac 1{2\pi}.
 \end{equation}

\begin{proposition}\label{proposition U}
    The set of critical points of the principal eigenfunction $\Phi$ on $D_0$ equals the circle $M\cap H$. Moreover, $\Phi^{\prime\prime}(0) < 0$.
\end{proposition}
 \begin{proof}
   Since $\Phi>0$ in $(-R, R)$ and $\psi>0$ in $\mathbb{R}$ with $\psi^\prime(0)=0$, it follows from \eqref{principal eigenfunction} that $\Phi^\prime\psi$ is strictly decreasing in $(-R,R)$ and $\Phi^{\prime\prime}(0) < 0$. Moreover, Hopf's boundary point lemma applied to \eqref{LB} yields 
   $$
   \Phi^\prime(-R)>0>\Phi^\prime(R).
   $$
These conditions lead to the existence of a unique point $r^*\in (-R,R)$ with $\Phi^\prime(r^*)=0$.
From the facts that $\psi(r)=\psi(-r)$, $\Phi>0$, and $\lambda_1$ is simple, we obtain 
$$
\Phi(r)=\Phi(-r).
$$ 
Differentiating this identity with respect to $r$  and letting $r=0$ lead to  $\Phi^\prime(0)=0$. Hence  $r^*=0$. Therefore, we conclude that the critical points of $\Phi$ on $D_0$ correspond to 
$$(r, \theta)\in \lbrace 0 \rbrace \times [0, 2\pi).$$
The proof is complete.
 \end{proof}

\setcounter{equation}{0}
\setcounter{theorem}{0}

   \section{The perturbed boundary }
  \label{sec: The perturbed boundary}  
    
   For $0< |\varepsilon| \ll 1$ and $n \in \mathbb{N}$, set $R_\varepsilon(\theta)= R+\varepsilon \cos (n\theta)$ where $R>|\varepsilon|$. We introduce a small periodic perturbation of $D_0$ by replacing $R$ with $R_\varepsilon$. So that, the perturbation $D_\varepsilon$ of $D_0$ is defined by  $D_\varepsilon= \lbrace x\in M | -R_\varepsilon(\theta)<r<R_\varepsilon(\theta)\rbrace$.  
   
We apply the following change of variables:
\begin{equation}\label{var}
    r=sR_\varepsilon(\theta).
\end{equation}
When $\varepsilon=0$ in particular, $R_\varepsilon(\theta)\equiv R$. We define the function $U=U(s)$ by 
\begin{equation}
\label{principal eigenfunction in s}
U(s) = \Phi(sR)\ \mbox{ for } \ s \in[-1,1].
\end{equation}
Then \eqref{principal eigenfunction} is equivalent to
\begin{equation}\label{properties of principal eigenfunction in s}
 -\frac1\psi\frac d{ds}\left(\psi \frac d{ds}U\right)=R^2\lambda_1 U  \mbox{ and }  U > 0\ \mbox{ in } (-1,1), \ U(\pm 1)=0, \int_{-1}^1U^2\psi ds = \frac 1{2\pi R},
 \end{equation}
 where $\psi=\psi(sR)$.
  The domain $D_\varepsilon$ is reparameterized as
\begin{equation*}
\begin{cases}
x_1=\psi(sR_\varepsilon(\theta)) \cos \theta, \\
x_2=\psi(sR_\varepsilon(\theta)) \sin \theta, \quad ((s, \theta)\in I :=(-1,1)\times \mathbb{S}^1 ) \\ 
x_3=\chi(sR_\varepsilon(\theta)),
\end{cases}
\end{equation*} 
where $[0,2\pi)$ is regarded as the unit circle $\mathbb S^1$ by identifying $0$ with $2\pi$.
The Riemannian metric $g^\varepsilon=(g^\varepsilon_{ij})$ on $D_\varepsilon$ is given by
\begin{equation*}
(g^\varepsilon_{ij})_{i,j=1,2}=
\begin{pmatrix}
R^2_\varepsilon(\theta) & sR_\varepsilon(\theta) R^\prime_\varepsilon (\theta)\\
sR_\varepsilon(\theta) R^\prime_\varepsilon (\theta) & s^2 (R^\prime_\varepsilon (\theta))^2+\psi^2(sR_\varepsilon(\theta))
\end{pmatrix},
\end{equation*}
the area element on $D_\varepsilon$ is $dV_g^\varepsilon=\sqrt{|g^\varepsilon|} dr d\theta= R_\varepsilon(\theta) \psi(s R_\varepsilon(\theta)) ds d\theta$, and
the Riemannian gradient $\nabla_{g^\varepsilon} u$ of $u$ with respect to $g^\varepsilon$ on $D_\varepsilon$ is  given by
\begin{equation*}
 \nabla_{g^\varepsilon} u =
 \begin{pmatrix}
\left( \dfrac{1}{R^2_\varepsilon(\theta)}+ \dfrac{s^2(R^\prime_\varepsilon)^2}{R^2_\varepsilon(\theta) \psi^2(s R_\varepsilon(\theta))} \right) u_s - \dfrac{sR^\prime_\varepsilon(\theta)}{R_\varepsilon(\theta)\psi^2(sR_\varepsilon(\theta))} u_\theta\\[0.25cm]
 - \dfrac{sR^\prime_\varepsilon(\theta)}{R_\varepsilon(\theta)\psi^2(sR_\varepsilon(\theta))} u_s + \dfrac{1}{\psi^2(s R_\varepsilon(\theta))} u_\theta
 \end{pmatrix}.
 \end{equation*}

 Hence, the Laplace-Beltrami operator $\Delta_{g^\varepsilon}$ on $D_\varepsilon$ is given by
\begin{align}
 \Delta_{g^\varepsilon} u
={}&
\left(
\dfrac{1}{R_\varepsilon^2(\theta)}
+\dfrac{s^2\left(R_\varepsilon'(\theta)\right)^2}
{R_\varepsilon^2(\theta)\psi^2(sR_\varepsilon(\theta))}
\right)\!u_{ss}-\dfrac{2sR_\varepsilon'(\theta)}
{R_\varepsilon(\theta)\psi^2(sR_\varepsilon(\theta))}
u_{s\theta}+\dfrac{1}
{\psi^2(sR_\varepsilon(\theta))}
u_{\theta\theta}\nonumber
\\[6pt]
&
+\left(
\dfrac{\psi'(sR_\varepsilon(\theta))}
{R_\varepsilon(\theta)\psi(sR_\varepsilon(\theta))}
+\dfrac{2s\left(R_\varepsilon'(\theta)\right)^2}
{R_\varepsilon^2(\theta)\psi^2(sR_\varepsilon(\theta))}
-\dfrac{sR_\varepsilon''(\theta)}
{R_\varepsilon(\theta)\psi^2(sR_\varepsilon(\theta))}
\right)\!u_s. \label{LBE}
\end{align}

 Let $u^\varepsilon=u^\varepsilon(s, \theta)$ be the principal eigenfunction  that satisfies $\eqref{LB}$ where $D$ is replaced by $D_\varepsilon$. Then, $u^\varepsilon$ satisfies
 
\begin{numcases}{} \label{LBE0}
\Delta_{g^\varepsilon}u^\varepsilon+\lambda^\varepsilon_1 u^\varepsilon=0\ \mbox{ in }D_\varepsilon,\\[7pt]\label{LBE1}
u^\varepsilon>0\ \mbox{ in }D_\varepsilon, \quad u^\varepsilon=0\ \mbox{ on }\partial D_\varepsilon ,\\[7pt]\label{LBE2}
\|u^\varepsilon\|_{L^2(D_\varepsilon)}=1.
\end{numcases}
Note that $u^0=U$ and $\lambda_1^0=\lambda_1$.

By applying the implicit function theorem to problem \eqref{LBE0}-\eqref{LBE2} and following the argument in \cite[Example 3.2, pp. 32--33]{henry2005}, we obtain that, for sufficiently small $\varepsilon$, the principal eigenfunction $u^\varepsilon$ on $D_\varepsilon$ is close to the principal eigenfunction $U$ on $D_0$ in $C^2$-topology.
\vspace{7pt}
\begin{proposition}\label{proposition ue}
    Let $u^\varepsilon$ be the principal eigenfunction of \eqref{LB} where $D$ is replaced by $D_\varepsilon$. Then, there exists $\varepsilon_0>0$ such that, for arbitrary $|\varepsilon|\in (0, \varepsilon_0)$, there is a corresponding $\delta_0(\varepsilon)$ with $\lim\limits_{\varepsilon\to 0}\delta_0(\varepsilon)=0$ for which  $|\varepsilon| \in (0, \varepsilon_0)$, implies 
    $$
    \Vert u^\varepsilon-U\Vert_{C^2(I)}< \delta_0(\varepsilon),
    $$ 
  where $U$ is given by \eqref{principal eigenfunction in s}.
\end{proposition}

\setcounter{equation}{0}
\setcounter{theorem}{0}

\section{Proof of Theorem 1.1}
\label{sec: Proof of Theorem 1.1}

Let $u^\epsilon$ be the principal eigenfunction of \eqref{LB} where $D$ is replaced by  $D_\varepsilon$ as described in Proposition \ref{proposition ue}, and let $\theta_k=\frac {k\pi}n$ with $k=0,1,2,\dots,2n-1$. In view of the symmetry of $D_\varepsilon$ as a part of the surface of revolution $M$,  the uniqueness of the principle eigenfunction $u_\varepsilon$ yields that $u_\varepsilon$ is symmetric with respect to any one of the following $n+1$ hyperplanes in $\mathbb R^3$:
\begin{equation}
\label{symmetry planes}
\{ x \in \mathbb R^3\, |\, x_3=0\},\ \{ x \in \mathbb R^3\, |\, -x_1\sin \theta_k + x_2\cos \theta_k = 0\} \mbox{ with } k=0, 1, \dots, n\!-\!1.
\end{equation}
Hence, we infer that, for every $\theta \in \mathbb S^1 (= [0, 2\pi))$ and every $s \in [-1,1]$, 
\begin{equation}\label{critical}
    \dfrac{\partial u^\varepsilon}{\partial s}(0, \theta)= \dfrac{\partial u^\varepsilon}{\partial \theta}(s, \theta_k) =0  \mbox{ with } k=0, 1, \dots, 2n\!-\!1.
\end{equation}
Therefore, $u^\varepsilon$ has at least $2n$ critical points:
\begin{equation}
\label{2n critical points}
(0,\theta_k)  \mbox{ with } k=0, 1, \dots, 2n\!-\!1,
\end{equation}
and it  suffices to show that $u^\varepsilon$ has no other critical points if $|\varepsilon| > 0$ is sufficiently small.
 
Proposition \ref{proposition U} shows that $\dfrac d{ds}U(s)=0$ only if $s=0$ and $\dfrac {d^2}{ds^2}U(0)<0$. Therefore, it follows from Proposition \ref{proposition ue} that there exist $\delta>0$ and $\varepsilon_1\in (0,\varepsilon_0)$ satisfying 
\begin{align}\label{partial eq}
    \begin{cases}
        \dfrac{\partial u^\varepsilon}{\partial s}>0 \quad \mbox{for every } s\in[-1, -\delta],\\[7pt]
        \dfrac{\partial u^\varepsilon}{\partial s}<0 \quad \mbox{for every } s\in[\delta, 1],\\[7pt]
        \dfrac{\partial^2 u^\varepsilon}{\partial s^2}<0 \quad \mbox{for every } s\in[-2\delta, 2\delta],
    \end{cases}
\end{align}
whenever $|\varepsilon|\leq \varepsilon_1$.

From \eqref{critical} and \eqref{partial eq}, if $|\varepsilon|\leq\varepsilon_1$, we deduce that the set of critical points of the principal eigenfunction $u^\varepsilon$ on $D_\varepsilon$ lies in $\{0\}\times\mathbb{S}^1$. To identify all the critical points of the principal eigenfunction $u^\varepsilon$ on $D_\varepsilon$, we only need to examine the derivatives of $u^\varepsilon$ with respect to $\theta$ up to the second order for $(s, \theta)\in \{0\}\times \mathbb{S}^1$. 

The principal eigenfunction $u^\varepsilon$ may be expressed as
\begin{equation}\label{ue}
u^\varepsilon=U+\varepsilon\dfrac{\partial u^\varepsilon}{\partial \varepsilon}\bigg|_{\varepsilon=0}+\smallO (\varepsilon)\qquad \mbox{as } \varepsilon \to 0.
    \end{equation}
Set $V=\dfrac{\partial u^\varepsilon}{\partial \varepsilon}\bigg|_{\varepsilon=0}
$. Since $u^\varepsilon$ satisfies the Dirichlet boundary condition, we have
\begin{equation}\label{boundaryV}
    V(-1, \theta)=V(1, \theta)=0 \quad \mbox{for every } \theta \in \mathbb S^1.
\end{equation}
Together with \eqref{ue}, we obtain the following derivatives of $u^\varepsilon$ with respect to $\theta$ up to the second order.
\begin{equation}\label{u_e theta}
\dfrac{\partial u^\varepsilon}{\partial \theta}=\varepsilon V_\theta +\smallO(\varepsilon) \quad \mbox{and} \quad \dfrac{\partial^2 u^\varepsilon}{\partial \theta^2}=\varepsilon V_{\theta\theta }+\smallO(\varepsilon) \quad \mbox{ as } \varepsilon \to 0.
\end{equation}
Setting  $\varepsilon=0$ after differentiating \eqref{LBE0} with respect to $\varepsilon$ and using the differential equation of \eqref{properties of principal eigenfunction in s} yield
\begin{align}
   & \Delta_g V+\lambda_1 V+\dfrac{\partial \lambda_1^\varepsilon}{\partial \varepsilon}\bigg|_{\varepsilon=0} U \nonumber \\&=-\dfrac{\cos{(n\theta)}}{R\psi(sR)}\biggl[ 2\psi(sR)\lambda_1 U+\left( s\psi^{\prime\prime}(sR)-\dfrac{\left(\psi^\prime(sR)\right)^2}{\psi(sR)}s+\dfrac{\psi^\prime(sR)}{R}+\dfrac{n^2s}{\psi(sR)}\right)\frac d{ds}U\biggr]\label{e0}
\end{align}
for every $(s,\theta)\in I$. Then, multiplying \eqref{e0} by $U$ and integrating it over $I$ lead to 
\begin{equation*}
    \int\limits_I \biggl\{\left(\Delta_g V+\lambda_1 V \right) U + \dfrac{\partial \lambda_1^\varepsilon}{\partial \varepsilon}\bigg|_{\varepsilon=0} U^2\biggr\} d\sigma=0,
\end{equation*}
where $d\sigma=R\psi(sR)dsd\theta$. 
By using integration by parts along with the fact that  $\int\limits_I U^2 d\sigma=1$, we obtain
\begin{equation*}
    \int\limits_I \left(\Delta_g U+\lambda_1 U \right) V d\sigma+ \dfrac{\partial \lambda_1^\varepsilon}{\partial \varepsilon}\bigg|_{\varepsilon=0} =0.
\end{equation*}
Since $\Delta_g U+\lambda_1 U=0$, it follows that $\dfrac{\partial \lambda_1^\varepsilon}{\partial \varepsilon}\bigg|_{\varepsilon=0} =0$. Hence, 
\begin{align}
 \Delta_g V+\lambda_1 V\quad&&\nonumber\\
  =-\dfrac{\cos{(n\theta)}}{R\psi(sR)}&&\!\!\!\!\!\!\biggl[ 2\psi(sR)\lambda_1 U+\left( s\psi^{\prime\prime}(sR)-\dfrac{\left(\psi^\prime(sR)\right)^2}{\psi(sR)}s+\dfrac{\psi^\prime(sR)}{R}+\dfrac{n^2s}{\psi(sR)}\right)\frac d{ds}U\biggr].\label{DV}
\end{align}
Here, the right-hand side of \eqref{DV} can be regarded as a product of a function of one variable $s$ and a function of one variable $\theta$, and the left-hand side of \eqref{DV} features only $\theta$-independent coefficients. Since the elliptic regularity theory (see \cite{gilbarg-trudinger1983}) allows us to differentiate both sides of \eqref{DV} twice with respect to $\theta$, we obtain

\begin{equation*}
    \Delta_g \left(\dfrac{V_{\theta\theta}}{n^2}+V\right)+\lambda_1 \left(\dfrac{V_{\theta\theta}}{n^2}+V\right)=0 \ \mbox{ in } D_0.
\end{equation*}
Additionally, by \eqref{boundaryV}
\begin{equation*}
 \dfrac{V_{\theta\theta}}{n^2}+V=0  \ \mbox{ on } \partial D_0.
\end{equation*}
Since the first eigenvalue $\lambda_1$ is simple, we may write
\begin{equation*}
    \dfrac{V_{\theta\theta}}{n^2}+V=cU
\end{equation*}
for some constant $c\in \mathbb{R}$. Thus, $V$ is given by 
\begin{equation} \label{eqV}  V(s,\theta)=C_1(s)\cos{(n\theta)}+C_2(s)\sin{(n\theta)}+cU \qquad \mbox{ for every } (s,\theta) \in I,
\end{equation} 
for some functions $C_1(s), C_1(s)$ of class $C^2$. By \eqref{boundaryV}, we get
\begin{equation*}
    C_1(-1)=C_2(-1)=C_1(1)=C_2(1)=0.
\end{equation*}

By substituting \eqref{eqV} into \eqref{DV}, we derive two separate equations for $C_1(s)$ and $C_2(s)$ as follows.
\begin{align}
    &\dfrac{1}{\psi}\frac {d}{ds}\!\left(\psi \frac d{ds}C_1\right)-R^2E(s)C_1=-\dfrac{R}{\psi}F(s),\label{C1}\\
    &\dfrac{1}{\psi}\frac d{ds}\!\left(\psi \frac d{ds}C_2\right)-R^2E(s)C_2=0, \label{C2}
\end{align}
where we set
\begin{align}
&E(s)=\dfrac{n^2}{\psi^2(sR)}-\lambda_1,\, \label{eq E}
    \\&F(s)= 2\psi(sR)\lambda_1 U+\left( s\psi^{\prime\prime}(sR)-\dfrac{\left(\psi^\prime(sR)\right)^2}{\psi(sR)}s+\dfrac{\psi^\prime(sR)}{R}+\dfrac{n^2s}{\psi(sR)}\right)\frac d{ds}U. \label{eq F}
\end{align}
Then the inequality $E > -\lambda_1$ implies that $C_2\equiv 0$. Indeed, the change of variables $r=sR$ convert the Poincar\'e inequality
$$
\lambda_1\int_{-R}^R\varphi^2\psi dr \le \int_{-R}^R\Bigl(\frac {d\varphi}{d r}\Bigr)^2\psi dr \ \mbox{ for } \varphi \in H_0^1((-R,R))
$$
into
\begin{equation}
\label{Poincare}
R^2\lambda_1\int_{-1}^1\varphi^2\psi ds \le \int_{-1}^1\Bigl(\frac {d\varphi}{d s}\Bigr)^2\psi ds \ \mbox{ for } \varphi \in H_0^1((-1,1)).
\end{equation}
Multiplying \eqref{C2} by $C_2\psi$ and  integrating by parts yield that
\begin{equation}
\label{integral identity}
\int_{-1}^1\Bigl(\frac {d C_2}{ds}\Bigr)^2\psi ds +R^2\int_{-1}^1E(s)C_2^2 \psi ds=0.
\end{equation}
Hence, by substituting $\varphi =C_2$ into \eqref{Poincare}  and combining it with \eqref{integral identity}, we obtain
$$
R^2\int_{-1}^1(\lambda_1+E)C_2^2 \psi ds\le0.
$$
 Thus, since $\lambda_1+E >0$, we conclude that $C_2 \equiv 0$ and by \eqref{eqV}
\begin{equation}\label{eq V}
    V(s, \theta)=C_1(s) \cos{(n \theta)} +c U \mbox{ for every } (s, \theta)\in I.
\end{equation}
To evaluate $V(s,\theta)$ at $s=0$, we need to evaluate $C_1(0)$. In
Proposition \ref{C1(0)} below, we  show that $C_1(0$) is positive. 

Then the derivative of \eqref{eq V} with respect to $\theta$ up to the second order is given by 
\begin{equation}
    \begin{cases}\label{V theta}
        V_\theta(0,\theta)\neq 0\quad \mbox{if}\quad \theta \notin \lbrace\theta_k : k = 0, 1,2,\dots,2n\!-\!1 \rbrace,\\
         V_{\theta\theta}(0,\theta)\neq 0\quad \mbox{if}\quad \theta \in \lbrace\theta_k : k = 0, 1,2,\dots,2n\!-\!1 \rbrace.
    \end{cases}
\end{equation}
 This fact, together with  \eqref{u_e theta} and \eqref{critical}, implies that there exists $\varepsilon_2 \in (0,\varepsilon_1)$ and $\tau > 0$ satisfying
\vspace*{5pt}
\begin{equation*}
    \begin{cases}
        \dfrac{\partial u^\varepsilon}{\partial \theta}(0, \theta)\neq 0\quad \mbox{ if }\theta \notin \bigcup\limits_{k=0}^{2n-1}\mathcal{N}_k(\tau),
        \\[7pt]
         \dfrac{\partial^2 u^\varepsilon}{\partial \theta^2}(0, \theta)<0 \quad \mbox{ if }\varepsilon >0 \mbox{ and }\theta \in  \mathcal{N}_k(2\tau),\,\, k\mbox{  is an even number in } \{0,1,2,\dots, 2n\!-\!1\},\\[7pt]
       \dfrac{\partial^2 u^\varepsilon}{\partial \theta^2}(0, \theta)>0 \quad \mbox{ if }\varepsilon >0 \mbox{ and }\theta\in  \mathcal{N}_k(2\tau),\,\, k\mbox{  is an odd number in } \{0,1,2,\dots, 2n\!-\!1\},\\[7pt]
         \dfrac{\partial^2 u^\varepsilon}{\partial \theta^2}(0, \theta)>0 \quad \mbox{ if }\varepsilon<0\mbox{ and }\theta\in  \mathcal{N}_k(2\tau),\,\,k \mbox{  is an even number in } \{0,1,2,\dots, 2n\!-\!1\},\\[7pt]
         \dfrac{\partial^2 u^\varepsilon}{\partial \theta^2}(0, \theta)<0 \quad \mbox{ if }\varepsilon <0 \mbox{ and }\theta \in  \mathcal{N}_k(2\tau),\,\, k\mbox{  is an odd number in } \{0,1,2,\dots, 2n\!-\!1\},
    \end{cases}
\end{equation*}

\noindent 
where $\mathcal{N}_k(t)= [\theta_k-t, \theta_k+t]$ for $t > 0$ and $0 <|\varepsilon|\leq \varepsilon_2$. Thus, 
we infer from \eqref{2n critical points} that, if $0 <|\varepsilon|\leq \varepsilon_2$,  the set of the critical point of the principal eigenfunction $u^\varepsilon$ on $D_\varepsilon$ is exactly given by 
$$
\{ (0, \theta_k) \,\big
|\, k=0,1,2,\dots, 2n\!-\!1\},
$$
yielding exactly $2n$ critical points on $D_\varepsilon$. This completes the proof of Theorem \ref{main theorem}.
\qed

It remains to prove the following proposition.
\begin{proposition}\label{C1(0)}
    For every $n \in \mathbb{N}, \,C_1(0)>0$.
\end{proposition}
\begin{proof}
By \eqref{properties of principal eigenfunction in s}, the function $U(s)$ given by \eqref{principal eigenfunction in s} satisfies
\begin{numcases}{}
\frac {d^2}{ds^2}U(s)
+\dfrac{R\psi^\prime(sR)}{\psi(sR)}\frac d{ds}U(s)
=-R^2\lambda_1 U(s), \quad s\in(-1,1),
\label{LBsR}\\[5pt]
U(-1)=U(1)=0. \notag
\end{numcases}
By differentiating \eqref{LBsR} with respect to $s$, we obtain
\begin{equation}\label{UUU}
    \frac {d^3}{ds^3}U(s)+\dfrac{R\psi^\prime(sR)}{\psi(sR)}\frac {d^2}{ds^2}U(s)+R^2\left(\dfrac{\psi^{\prime\prime}(sR)}{\psi(sR)}-\dfrac{\left(\psi^\prime(sR)\right)^2}{\psi^2(sR)}\right)\frac {d}{ds}U(s)=-R^2\lambda_1 \frac {d}{ds}U(s).
\end{equation}
    
   Let us define the function $W=W(s)$ and the differential operator $L$ by 
    \begin{align}\label{operator L}
      W(s)=s\frac d{ds}U(s) \ \mbox{ and }\   L[u]=\dfrac{d^2}{ds^2}u+\dfrac{R\psi^\prime(sR)}{\psi(sR)}\frac{d}{ds}u-R^2E(s)u.
    \end{align}
Then it follows that 
\begin{align}
&\frac d{ds}U(s)=s^{-1}W(s), \quad
    \frac {d^2}{ds^2}U(s)=s^{-1}\frac d{ds}W(s)-s^{-2}W(s),\label{U1}\\
 &   \frac {d^3}{ds^3}U(s)=s^{-1}\frac{d^2}{ds^2}W(s)-2s^{-2}\frac d{ds}W(s)+2s^{-3}W(s)\label{U2}.
\end{align}
Replacing the corresponding terms in \eqref{UUU} by  \eqref{U1} and \eqref{U2} and then multiplying both sides by \(s\) yield
\begin{align}
     &\frac {d^2}{ds^2}W+\dfrac{R\psi^\prime(sR)}{\psi(sR)}\frac d{ds}W \nonumber \\&=2s^{-1}\frac d{ds}W+\left(-2s^{-2}+s^{-1}\dfrac{R\psi^\prime(sR)}{\psi(sR)}-\dfrac{R^2\psi^{\prime\prime}(sR)}{\psi(sR)}+\dfrac{R^2\left(\psi^\prime(sR)\right)^2}{\psi^2(sR)}-R^2\lambda_1\right)W.\nonumber
\end{align}
Thus, since $\lambda_1+E(s)=\dfrac{n^2}{\psi^2(sR)}$, we obtain
\begin{align}
    L[W]=&2s^{-1}\frac{d}{ds}W \nonumber\\
    &+\left(-2s^{-2}+s^{-1}\dfrac{R\psi^\prime(sR)}{\psi(sR)}-\dfrac{R^2\psi^{\prime\prime}(sR)}{\psi(sR)}+\dfrac{R^2\left(\psi^\prime(sR)\right)^2}{\psi^2(sR)}-\dfrac{R^2n^2}{\psi^2(sR)}\right)W. \label{LW}
\end{align}
On the other hand, \eqref{C1} is read as 
\begin{align} \label{LC1}
     L[C_1]=-\dfrac{RF(s)}{\psi(sR)} \ \mbox{ for  }  s \in (-1,1).
\end{align}
Since the equation of \eqref{properties of principal eigenfunction in s} yields that 
$$
R^2\lambda_1U= -s^{-1}\frac d{ds}W+\left(s^{-2}-Rs^{-1}\frac {\psi^\prime(sR)}{\psi(sR)}\right)W,
$$
 it then follows from \eqref{eq F} that
\begin{align}
-\frac{R^2F(s)}{\psi(sR)} &= 2s^{-1}\frac d{ds}W-2\left(s^{-2}-Rs^{-1}\frac {\psi^\prime(sR)}{\psi(sR)}\right)W\nonumber\\
&\qquad -\frac{R^2}{\psi(sR)}\left( \psi^{\prime\prime}(sR)-\dfrac{\left(\psi^\prime(sR)\right)^2}{\psi(sR)}+s^{-1}\dfrac{\psi^\prime(sR)}{R}+\dfrac{n^2}{\psi(sR)}\right)W\nonumber\\
=2s^{-1}&\frac d{ds}W+\left( -2s^{-2}+s^{-1}\dfrac{R\psi^\prime(sR)}{\psi(sR)}-\dfrac{R^2\psi^{\prime\prime}(sR)}{\psi(sR)}+\dfrac{R^2\left(\psi^\prime(sR)\right)^2}{\psi^2(sR)}-\dfrac{R^2n^2}{\psi^2(sR)}\right)W.\nonumber
\end{align}
Therefore, by combining this with \eqref{LW} and \eqref{LC1}, we conclude that
\begin{equation}\label{LCV}
L[W-RC_1] = 0\ \mbox{ in } (-1,1).
\end{equation}
Moreover, since $\frac d{ds}U(-1)>0>\frac d{ds}U(1)$, we have $W(-1)=-\frac{d}{ds}U(-1)<0$, and $W(1)=\frac d{ds}U(1)<0$. Hence, recalling that $C_1(\pm1)=0$ yields 
\begin{equation}
  W-RC_1<0 \qquad \mbox{ on } \lbrace-1,1\rbrace. \label{LCV1}
\end{equation}
Since \eqref{LCV} and \eqref{LCV1} hold and $E(s)>-\lambda_1$, the same argument with the Poincar\'e inequality \eqref{Poincare} as in the proof of $C_2\equiv 0$ yields that $\max\{W-RC_1,0\} \equiv 0$ in $(-1,1)$ and then by the strong maximum principle 
$$
W-RC_1 < 0\ \mbox{  in } (-1,1). 
$$
Therefore $C_1(0)$ must be positive, since $W(0)=0$.
 \end{proof}

\setcounter{equation}{0}
\setcounter{theorem}{0}

\begin{appendices}
\section*{Worked Example for the Cylinder}
Now, let $M$ be the cylindrical surface parametrized by
\begin{equation*}
    X(r,\theta)=(k\cos\theta,k\sin\theta,r),
    \quad k>0,\quad r\in \mathbb R,\quad \theta\in[0,2\pi).
\end{equation*}
Then, the Riemannian metric is given by
\[
g=
\begin{pmatrix}
1 &
0\\
0&
k^2
\end{pmatrix},
\]
the area element on $M$ is $dV_g=\sqrt{|g|} dr d\theta=k dr d\theta$, and
the Riemannian gradient $\nabla_g u$ of $u$ with respect to $g$ on $M$ is  given by
 \begin{equation*}
 \nabla_{g} u =
 \begin{pmatrix}
 \partial_r u \\[0.25cm]
 \dfrac{1}{k^2} \partial_\theta u
 \end{pmatrix}.
 \end{equation*}
Hence, the Laplace-Beltrami operator $\Delta_g$ on $M$ is given by
\begin{equation}\label{cylinder}
    \Delta_g u=u_{rr}+\dfrac{1}{k^2}u_{\theta\theta}. 
\end{equation} 

 For given  $R>0$, let $D_0$ be the domain in $M$ defined by $D_0=\lbrace x\in M | -R<x_3<R\rbrace$. Let $\Phi$ be the principal eigenfunction of \eqref{LB} where $D$ is replaced by $D_0$. Due to the symmetry of the cylinder, $\Phi$ is independent of $\theta$. Hence, $\Phi$  satisfies the following problem.
\begin{numcases}{}
\Phi_{rr}+\lambda_1\Phi=0\ \mbox{ in }D_0, \nonumber\\[7pt]
\Phi>0\ \mbox{ in }D_0, \quad \Phi=0\ \mbox{ on }
\partial D_0,  \label{LB Cylinder}\\[7pt]
 \int_{-R}^R\Phi^2dr=\frac 1{2\pi k},\nonumber
 \end{numcases}
where $\partial D_0=\{r=-R\}\cup\{r=R\}$. Let us introduce change of variables $r=sR$. Then, our problem becomes for $U(s)=\Phi(sR)$
\begin{numcases} {}
U_{ss}+ R^2\lambda_1U=0\ \mbox{ for } s\in(-1,1) \label{LB1 Cylinder}\\[7pt] 
U>0\ \mbox{ for } s\in(-1,1), \quad U(-1)=U(1)=0,\label{Boundary Cylinder}\\[7pt]
 \int_{-1}^1U^2ds=\frac 1{2\pi kR}. \label{L2}
\end{numcases}
Thus, it follows that $\lambda_1=\dfrac{\pi^2}{4R^2}$ and 
 \begin{equation*}
U(s)=\dfrac{1}{\sqrt{2\pi kR}} \cos{\left(\dfrac{\pi}{2}s\right)}\ \mbox{ for }\ s\in (-1,1).
\end{equation*} 

Let us perturb the domain $D_0$ in the cylindrical surface $M$ in the manner described in Section 3.
The parameterization of the perturbed domain $D_\varepsilon$ in the cylindrical surface $M$ is given by
\begin{equation*}
  X(s,\theta)
=
\left(
k\cos\theta,\,
k\sin\theta,\,
sR_\varepsilon(\theta)
\right).  
\end{equation*}
\begin{figure}[htbp]
\centering
\includegraphics[width=1\textwidth]{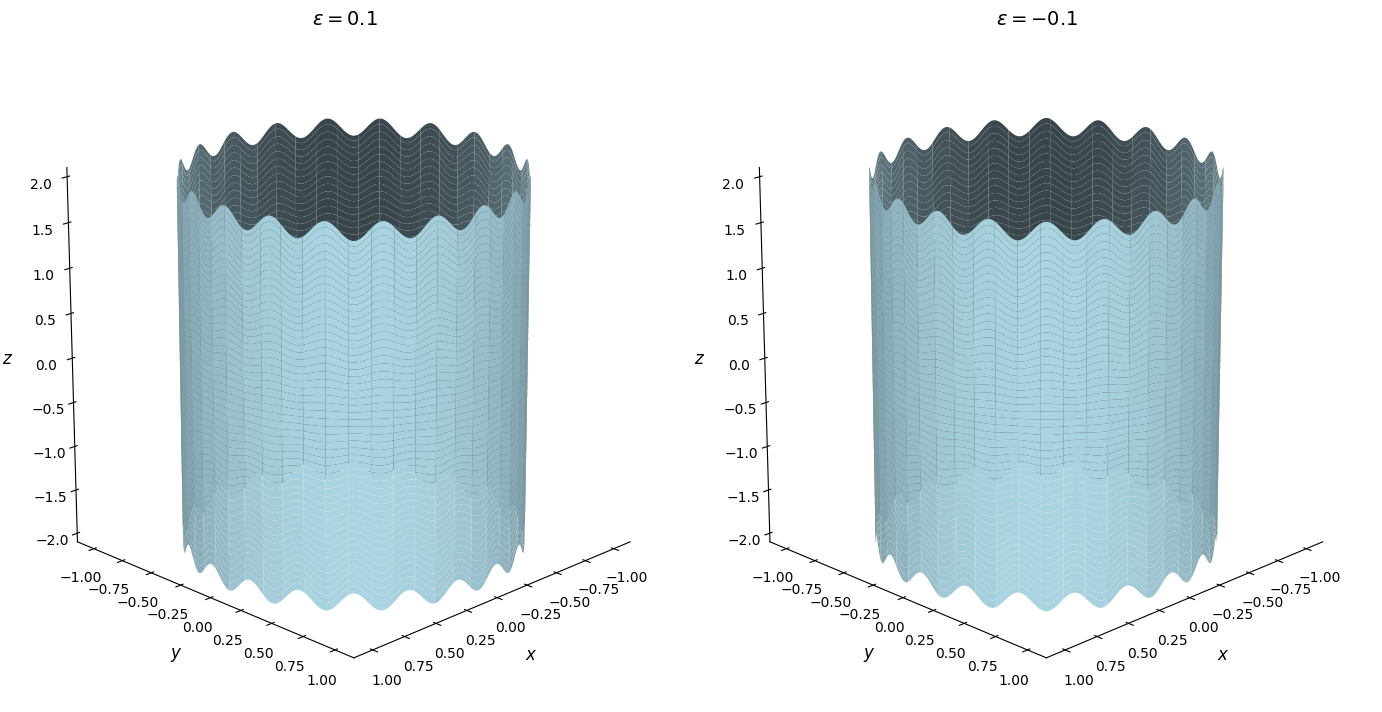}
    \caption{(Left) Perturbed domain in cylindrical surface with \(\varepsilon=0.1\), (right) perturbed cylindrical surface with \(\varepsilon=-0.1\). Both have \(k=1\), \(R=2\), and \(n=20\).}
\end{figure}

Hence, the Riemannian metric $g^\varepsilon$ is given by
\[
(g^\varepsilon_{ij})_{i,j=1,2}=
\begin{pmatrix}
R_\varepsilon^2 &
sR_\varepsilon R_\varepsilon'\\
sR_\varepsilon R_\varepsilon'&
k^2+s^2(R_\varepsilon')^2
\end{pmatrix},
\]
with
$
|g^\varepsilon|=k^2R_\varepsilon^2,
$
and the Riemannian gradient $\nabla_{g^\varepsilon}u$ of $u$ is given by
\begin{equation*}
\nabla_{g^\varepsilon} u
=
\begin{pmatrix}
\left(
\dfrac1{R_\varepsilon^2}
+\dfrac{s^2(R_\varepsilon')^2}{k^2R_\varepsilon^2}
\right)u_s
-\dfrac{sR_\varepsilon'}{k^2R_\varepsilon}u_\theta
\\[10pt]
-\dfrac{sR_\varepsilon'}{k^2R_\varepsilon}u_s
+\dfrac1{k^2}u_\theta
\end{pmatrix}.
\end{equation*}
Thus, the Laplace-Beltrami operator $\Delta_{g^\varepsilon}$ on $D_\varepsilon$ is given by
\begin{align*} \Delta_{g^\varepsilon} u ={}& \left( \frac1{R_\varepsilon^2} + \frac{s^2(R_\varepsilon')^2} {k^2R_\varepsilon^2} \right)u_{ss} - \frac{2sR_\varepsilon'} {k^2R_\varepsilon}u_{s\theta} + \frac1{k^2}u_{\theta\theta}  + \frac{s}{k^2} \left( 2\left( \frac{R_\varepsilon'}{R_\varepsilon} \right)^2 - \frac{R_\varepsilon''}{R_\varepsilon} \right)u_s. \end{align*} 

Let $u^\varepsilon=u^\varepsilon(s, \theta)$ be the principal eigenfunction
of the  following principal eigenvalue problem.
\begin{align}
    \begin{cases}
\Delta_{g^\varepsilon}u^\varepsilon+\lambda^\varepsilon_1 u^\varepsilon=0\ \mbox{ in }D_\varepsilon,\\[7pt]
u^\varepsilon>0\ \mbox{ in }D_\varepsilon, \quad u^\varepsilon=0\ \mbox{ on }\partial D_\varepsilon ,\\[7pt]
 \|u^\varepsilon\|_{L^2(D_\varepsilon)}=1.
    \end{cases}
\end{align}
Note that $u^0=U$ and $\lambda_1^0=\lambda_1$.
The principal eigenfunction $u^\epsilon$ may be expressed as
\begin{alignat*}{2}
u^\varepsilon&=U+\varepsilon\dfrac{\partial u^\varepsilon}{\partial \varepsilon}\bigg|_{\varepsilon=0}+\smallO(\varepsilon)&\quad&\mbox{as } \varepsilon \to 0,\\
&=\dfrac{1}{\sqrt{2\pi kR}} \cos{\left(\dfrac{\pi}{2}s\right)}+\smallO(\varepsilon) &\quad&\mbox{as } \varepsilon \to 0.
\end{alignat*}
We set $V=\varepsilon\dfrac{\partial u^\varepsilon}{\partial \varepsilon}\bigg|_{\varepsilon=0}$. Then, as in \eqref{eq V}, there exists a constant $c$ and a function $C_1(s)$ of class $C^2$ satisfying
\begin{align*}
&V(s, \theta)=C_1(s) \cos{(n\theta)}+c\left(\dfrac{1}{\sqrt{2\pi kR}} \cos{\left(\dfrac{\pi}{2}s\right)}\right),\\
&V(-1,\theta)=V(1,\theta)=0,
\end{align*}
for every $(s, \theta) \in I = (-1,1)\times \mathbb{S}^1$, and moreover, $C_1$ solves the following problem.
\begin{align} 
\begin{cases}
\label{C1 cylinder}
    \dfrac {d^2}{ds^2}C_1(s)-R^2EC_1(s)=-\dfrac{RF(s)}{k}.\\ 
    C_1(-1)=C_1(1)=0,
\end{cases}
\end{align}
where 
\begin{align}
&E=\dfrac{n^2}{k^2}-\lambda_1=\dfrac{n^2}{k^2}-\dfrac{\pi^2}{4R^2},\label{E cylinder}\\ 
&F(s)= 2k\lambda_1 U+\dfrac{sn^2}{k}U_s=2k\dfrac{\pi^2}{4R^2}\dfrac{1}{\sqrt{2\pi kR}} \cos{\left(\dfrac{\pi}{2}s\right)}-\dfrac{sn^2}{k}\dfrac{1}{\sqrt{2\pi kR}} \dfrac{\pi}{2}\sin{\left(\dfrac{\pi}{2}s\right)}. \label{F cylinder}
\end{align}
We distinguish two cases: (i) $E \ge 0$ and (ii) $ E < 0$.
In case (i), we have
\begin{equation*}
    C_1(s)=\frac{\pi}{2R\sqrt{2\pi kR}}\left(\frac{\cosh(R\sqrt{E}\,s)}{\cosh(R\sqrt{E})} - s\sin\left(\frac{\pi}{2}s\right)\right)\ \mbox{ for }\ s\in (-1,1),
\end{equation*}
and hence
\begin{equation}
    C_1(0)=\frac{\pi}{2R\sqrt{2\pi kR}\cosh(R\sqrt{E})} > 0.
\end{equation}
In case (ii), since $0 < R\sqrt{-E} < \frac \pi2$, we have
\begin{equation*}
    C_1(s)=\frac{\pi}{2R\sqrt{2\pi kR}}\left(\frac{\cos(R\sqrt{-E}\,s)}{\cos(R\sqrt{-E})} - s\sin\left(\frac{\pi}{2}s\right)\right)\ \mbox{ for }\ s\in (-1,1),
\end{equation*}
and hence
\begin{equation}
    C_1(0)=\frac{\pi}{2R\sqrt{2\pi kR}\cos(R\sqrt{-E})} > 0.
\end{equation}
\end{appendices}


\end{document}